\documentclass[11pt,reqno]{amsart}
\usepackage[utf8]{inputenc}
\usepackage[T1]{fontenc}
\usepackage{amsmath,amssymb,amsthm,mathtools}
\usepackage[margin=1.1in]{geometry}
\usepackage{graphicx}
\usepackage{subcaption}
\usepackage{placeins}
\usepackage{xcolor}
\usepackage{algorithm}
\usepackage{algpseudocode}
\usepackage[colorlinks=true,linkcolor=blue!60!black,citecolor=blue!60!black,urlcolor=blue!60!black]{hyperref}
\usepackage[capitalise,noabbrev]{cleveref}

\newtheorem{theorem}{Theorem}[section]
\newtheorem{proposition}[theorem]{Proposition}
\newtheorem{lemma}[theorem]{Lemma}
\newtheorem{corollary}[theorem]{Corollary}
\theoremstyle{definition}
\newtheorem{definition}[theorem]{Definition}

\theoremstyle{remark}
\newtheorem{remark}{Remark}[section]

\newcommand{\C}{\mathbb{C}}
\newcommand{\R}{\mathbb{R}}

\newcommand{\BC}{\mathbb{BC}}
\newcommand{\ii}{\mathbf{i}}
\newcommand{\iu}{\mathbf{i_1}}
\newcommand{\ius}{\mathbf{i_1^2}}
\newcommand{\id}{\mathbf{i_2}}
\newcommand{\ids}{\mathbf{i_2^2}}
\newcommand{\jj}{\mathbf{j}}
\newcommand{\jjs}{\mathbf{j^2}}
\newcommand{\eo}{\mathbf{e_1}}
\newcommand{\eos}{\mathbf{e_1^2}}
\newcommand{\et}{\mathbf{e_2}}
\newcommand{\ets}{\mathbf{e_2^2}}
\newcommand{\Ci}{\C(\iu)}
\newcommand{\conj}[1]{\overline{#1}}
\newcommand{\dg}{\dagger_3}
\newcommand{\cross}{\times_{e}}
\newcommand{\Mstar}{\mathcal{M}^{*}_{p}}
\newcommand{\Mstartwo}{\mathcal{M}^{*}_{2,p}}
\newcommand{\Kstar}[1]{\mathcal{K}^{*}_{#1}}
\newcommand{\Kstartwo}[1]{\mathcal{K}^{*}_{2,#1}}
\newcommand{\Tstar}{\mathcal{T}^{*}_{p}}
\newcommand{\Rp}{R_p}
\newcommand{\dist}{d}
\newcommand{\norm}[1]{\left\lVert #1 \right\rVert}
\newcommand{\abs}[1]{\left\lvert #1 \right\rvert}
\newcommand{\B}{B}
\newcommand{\D}{\mathbb{D}}
\newcommand{\Disc}{D}
\DeclareMathOperator{\Real}{Re}
\DeclareMathOperator{\Imag}{Im}
\DeclareMathOperator{\spanR}{span_{\R}}

\title[The Anti-Tetrabrot]{A Generalized Mandelbar Set for Bicomplex Numbers}

\author{Pierre-Olivier Paris\'e}
\address{D\'epartement de math\'ematiques et d'informatique, Universit\'e du Qu\'ebec \`a Trois-Rivi\`eres, C.P.~500, Trois-Rivi\`eres, Qu\'ebec, G9A~5H7, Canada}
\email{pierre-olivier.parise@uqtr.ca}

\author{Dominic Rochon}
\address{D\'epartement de math\'ematiques et d'informatique, Universit\'e du Qu\'ebec \`a Trois-Rivi\`eres, C.P.~500, Trois-Rivi\`eres, Qu\'ebec, G9A~5H7, Canada}
\email{dominic.rochon@uqtr.ca}

\subjclass[2020]{Primary 37F10, 37F46; Secondary 30G35, 32A30, 28A80}
\keywords{Bicomplex numbers; Mandelbar set; multicorn; anti-holomorphic dynamics; Fatou--Julia theorem; divergence layers; distance estimation; ray marching; 3D fractals; Tetrabrot}

\begin{document}

\begin{abstract}
We study the bicomplex Mandelbar sets and filled-in Julia sets generated by the anti-holomorphic bicomplex polynomials $Q_c(\eta)=(\eta^{\dg})^p+c$, $p\ge 2$, where $\dg$ is the bicomplex conjugation acting as the usual complex conjugation on both idempotent components of $\eta$. For this conjugation, and only for this one, the bicomplex dynamics decouples into two independent copies of the complex Mandelbar dynamics $z\mapsto \conj{z}^{\,p}+c$. We prove a bicomplex Fatou--Julia theorem of degree $p$, a divergence-layer theorem that justifies the standard escape-time algorithm, and a rigorous, explicitly computable lower bound for the distance to the Mandelbar set, valid for every degree $p\ge 2$. Combined with the formula $\dist(\eta,X_1\cross X_2)^2=\tfrac12\big(\dist(\gamma_1,X_1)^2+\dist(\gamma_2,X_2)^2\big)$, where $\gamma_1,\gamma_2$ are the idempotent components of $\eta$, this bound gives a rigorous way to ray-march any three-dimensional cross-section of the bicomplex Mandelbar sets. The principal cross-section, in the subspace spanned by $1,\iu,\id$, is the anti-holomorphic counterpart of Rochon's Tetrabrot. We call it the \emph{Anti-Tetrabrot}.
\end{abstract}

\maketitle

\section{Introduction}\label{sec:intro}

The Mandelbrot set $\mathcal{M}$ is the set of parameters $c\in\C$ for which the orbit of the critical point $0$ under the quadratic polynomial $z\mapsto z^2+c$ stays bounded. Replacing the holomorphic map $z^2+c$ by its anti-holomorphic twin $z\mapsto \conj{z}^{\,2}+c$ produces the \emph{Mandelbar set}, also called the \emph{tricorn}. It was introduced and studied by Crowe, Hasson, Rippon and Strain-Clark \cite{CHRS89}, and Milnor \cite{Mil92} observed that tricorn-like structures appear naturally in the parameter space of real cubic polynomials. Nakane \cite{Nak93} proved that the tricorn is connected, and Nakane and Schleicher \cite{NS03} extended most of the theory to the \emph{multicorns}, the Mandelbar sets of degree $p\ge 2$ generated by $z\mapsto\conj{z}^{\,p}+c$. Although at first sight they look like slightly distorted Mandelbrot sets, the Mandelbar sets have their own, very different, fine structure: they are not path connected \cite{HS14}, their boundaries contain arcs of parabolic parameters, and rational parameter rays may fail to land \cite{IM16, MNS17, Muk15}.

In another direction, the second author introduced in \cite{Roc00} a commutative generalization of the Mandelbrot set to the four-dimensional algebra $\BC$ of bicomplex numbers, characterized its three-dimensional principal slice, the \emph{Tetrabrot}, and showed that it is best explored through its infinite \emph{divergence layers}. The corresponding bicomplex filled-in Julia sets were classified by a bicomplex Fatou--Julia theorem in \cite{Roc03}. These results were then extended to polynomials of arbitrary degree $p\ge 2$ and to the multicomplex setting \cite{GPR09, PR15, PR17, PRR17}, and turned into a rigorous rendering technique through bicomplex and tricomplex \emph{distance estimation} formulas \cite{MR05, BPR19}, which allow one to ray-march three-dimensional slices of the Multibrot and filled-in Julia sets.

Very recently, Demir, Ersoy and \"Ozt\"urk \cite{DEO26} combined the two directions and introduced the bicomplex Mandelbar sets associated with the three natural conjugations $\dagger_1,\dagger_2,\dagger_3$ of the bicomplex algebra, in the quadratic case $p=2$. A key observation of \cite{DEO26} is that the choice of the conjugation completely determines the coupling of the dynamics in the idempotent representation: for $\dagger_1$ and $\dagger_2$ the two idempotent components are cross-coupled, whereas for $\dagger_3$, the conjugation that acts as the ordinary complex conjugation on both idempotent components, the iteration decouples into two independent copies of the complex Mandelbar iteration. The authors of \cite{DEO26} asked for the higher-degree theory, for escape criteria adapted to the degree, and for the geometry of the corresponding three-dimensional slices.

The purpose of this article is to develop the theory of the bicomplex Mandelbar sets associated with the conjugation $\dagger_3$ for every degree $p\ge 2$, including a rigorous algorithm to draw the three-dimensional slices of the Mandelbar sets. The objects of study are the anti-holomorphic bicomplex polynomial
\[
Q_c(\eta) := (\eta^{\dg})^{p}+c,\qquad \eta,c\in\BC,\ p\ge 2,
\]
its Mandelbar set $\Mstartwo=\{c\in\BC:\ (Q_c^{\circ n}(0))_{n\ge 0}\text{ is bounded}\}$ and its filled-in Julia sets $\Kstartwo{c}=\{\eta\in\BC:\ (Q_c^{\circ n}(\eta))_{n\ge0}\text{ is bounded}\}$. Our main results are the following.
\begin{itemize}
\item \emph{Decoupling.} In the idempotent representation $\eta=\gamma_1\eo+\gamma_2\et$, the iteration of $Q_c$ is the pair of independent complex iterations $\gamma_i\mapsto\conj{\gamma_i}^{\,p}+c_i$, $i=1,2$. Consequently, $\Mstartwo=\Mstar\cross\Mstar$ and $\Kstartwo{c}=\Kstar{c_1}\cross\Kstar{c_2}$, where $\Mstar$ and $\Kstar{c}$ are the complex Mandelbar set of degree $p$ (the multicorn) and its filled-in Julia sets (\cref{sec:bicomplex}).
\item \emph{Fatou--Julia theorem.} A bicomplex filled-in Julia set $\Kstartwo{c}$ is connected if and only if $c\in\Mstartwo$; it is a Cantor set in $\R^4$ if and only if $0$ lies in the strong basin of attraction of infinity; otherwise it is disconnected but not totally disconnected (\cref{thm:FJ-bicomplex}). The proof rests on the corresponding dichotomy for the complex Mandelbar dynamics, for which we give a short proof by passing to the second iterate $f_c\circ f_c$, a holomorphic polynomial of degree $p^2$ all of whose critical orbits are contained in the orbit of $0$ (\cref{thm:FJ-complex}).
\item \emph{Divergence layers.} We prove that $\Mstartwo$ is contained in the closed bicomplex discus of radius $\Rp:=2^{1/(p-1)}$, that a parameter lies in $\Mstartwo$ if and only if $\norm{Q_c^{\circ n}(0)}\le \Rp$ for all $n$, and that the sets of parameters surviving $N$ iterations decrease to $\Mstartwo$ in the Hausdorff metric (\cref{thm:layers}). This is exactly what is needed to justify the classical escape-time algorithm.
\item \emph{Distance estimation.} For the Mandelbar set, the classical Schwarz--Koebe argument giving a two-sided estimate of the distance to the Multibrot sets \cite{BPR19} breaks down, because the uniformizing map of $\C\setminus\Mstar$ is real-analytic but not conformal \cite{Nak93,NS03}. We replace it by an elementary argument giving a rigorous, explicitly computable lower bound for $\dist(c,\Mstar)$ obtained from a majorant of the orbit of $0$ under perturbations of $c$ (\cref{thm:DE-mandelbar,cor:DE-explicit}). 
The bound lifts to $\BC$ through $\dist(\eta,X_1\cross X_2)^2=\tfrac12(\dist(\gamma_1,X_1)^2+\dist(\gamma_2,X_2)^2)$ (\cref{thm:dist-product}).
\item \emph{The Anti-Tetrabrot.} The principal slice $\Tstar:=\Mstartwo\cap\spanR\{1,\iu,\id\}$ is the union over $y\in\R$ of the sets $[(\Mstar-y\iu)\cap(\Mstar+y\iu)]+y\id$; it contains $\Mstar$ as two perpendicular slices, has the reflection symmetries of the Tetrabrot, and its distance function is bounded from below by an explicit formula that makes ray marching possible (\cref{sec:slices}). Since the Tetrabrot is the slice $\mathcal{M}^{2}_{2}\cap\spanR\{1,\iu,\id\}$ of the bicomplex Mandelbrot set \cite{Roc00}, we call $\mathcal{T}_2^\ast$ the \emph{Anti-Tetrabrot}. We believe it is the faithful three-dimensional generalization of the Mandelbar set.
\end{itemize}

The rest of the paper is organized as follows. \Cref{sec:prelim} recalls the bicomplex numbers and proves the decoupling. \cref{sec:complex} treats the complex Mandelbar dynamics of degree $p$. \cref{sec:bicomplex} transfers the results to $\BC$. \cref{sec:slices} is devoted to the Anti-Tetrabrot and to the ray-marching algorithm. The proofs of the results of \cref{subsec:DE-mandelbar} are gathered in Appendix \ref{app:proofs}.

\section{Preliminaries on bicomplex numbers}\label{sec:prelim}

We recall the facts we need about bicomplex numbers. See \cite{LESSV15, Pri91, RS04} for a systematic treatment. The \emph{bicomplex numbers} are
\[
\BC := \{\,\eta = z_1 + z_2\,\id \ :\ z_1,z_2\in\Ci\,\},\qquad \Ci:=\{x+y\,\iu : x,y\in\R\},
\]
where $\iu$ and $\id$ are two commuting imaginary units, $\ius=\ids=-1$, $\iu\id=\id\iu=:\jj$, so that $\jjs=1$ ($\jj$ is a hyperbolic unit). Every $\eta\in\BC$ can be written uniquely as $\eta=x_1+x_2\iu+x_3\id+x_4\jj$ with $x_1,\dots,x_4\in\R$, and $\BC$ is a commutative ring with unit, isomorphic to $\R^4$ as a real vector space. Addition and multiplication are defined as follows: for $\eta=z_1+z_2\id$ and $\zeta=w_1+w_2\id$,
\[  
    \eta + \zeta := (z_1 + w_1) + (z_2 + w_2) \, \id \quad \text{and} \quad \eta\zeta = (z_1w_1 - z_2w_2) + (z_1w_2+z_2w_1) \, \id .
\]
We use the Euclidean norm of $\R^4$ on elements of the set $\BC$: 
\begin{equation}\label{eq:norm}
\norm{\eta} := \sqrt{\abs{z_1}^2+\abs{z_2}^2}=\sqrt{x_1^2+x_2^2+x_3^2+x_4^2},
\end{equation}
where $\abs{\cdot}$ is the modulus of $\Ci$. The norm is not multiplicative but satisfies $\norm{\eta\zeta}\le\sqrt{2}\,\norm{\eta}\norm{\zeta}$. For $\eta\in\BC$ and a non-empty set $X\subseteq\BC$, we write $\dist(\eta,X):=\inf\{\norm{\zeta-\eta}:\zeta\in X\}$ for the distance from $\eta$ to $X$.

\subsection{Idempotent representation}
The two elements
\[
\eo := \frac{1+\jj}{2},\qquad \et := \frac{1-\jj}{2}
\]
satisfy $\eos=\eo$, $\ets=\et$, $\eo\et=0$ and $\eo+\et=1$. Every bicomplex number has the unique \emph{idempotent representation}
\begin{equation}\label{eq:idem}
\eta = z_1+z_2\id = (z_1 - z_2\iu)\,\eo + (z_1+z_2\iu)\,\et =: \gamma_1\,\eo + \gamma_2\,\et,
\end{equation}
with $\gamma_1,\gamma_2\in\Ci$. Because $\eo\et=0$, the ring operations are performed component-wise in this representation: if $\eta=\gamma_1\eo+\gamma_2\et$ and $\zeta=\delta_1\eo+\delta_2\et$, then 
\[  
    \eta+\zeta=(\gamma_1+\delta_1)\eo+(\gamma_2+\delta_2)\et ,  \quad \eta\zeta=\gamma_1\delta_1\eo+\gamma_2\delta_2\et
\]
and, for every integer $n\ge 1$,
\begin{equation}\label{eq:power}
\eta^n = \gamma_1^n\,\eo+\gamma_2^n\,\et .
\end{equation}
In particular, $\eta$ is invertible if and only if $\gamma_1\gamma_2\neq 0$. A direct computation from \eqref{eq:idem} gives the norm in idempotent coordinates:
\begin{equation}\label{eq:norm-idem}
\norm{\eta} = \sqrt{\frac{\abs{\gamma_1}^2+\abs{\gamma_2}^2}{2}} .
\end{equation}
Formula \eqref{eq:norm-idem} shows that a sequence in $\BC$ is bounded if and only if both sequences of idempotent components are bounded, and that the map
\begin{equation}\label{eq:Gamma}
\Gamma : \Ci\times\Ci \to \BC,\qquad (\gamma_1,\gamma_2)\mapsto \gamma_1\eo+\gamma_2\et,
\end{equation}
is a linear homeomorphism (it is even a similarity up to the factor $1/\sqrt2$).

\subsection{Cartesian products and discus}
Following \cite{Roc00}, for $X_1,X_2\subseteq\Ci$ we define the $\BC$-Cartesian product
\[
X_1\cross X_2 := \{\,\gamma_1\eo+\gamma_2\et\ :\ \gamma_1\in X_1,\ \gamma_2\in X_2\,\} = \Gamma(X_1\times X_2).
\]
Since $\Gamma$ is a homeomorphism, $X_1\cross X_2$ is compact (resp.\ connected, resp.\ totally disconnected, resp.\ perfect) if and only if $X_1\times X_2$ is. In particular, $X_1\cross X_2$ is compact and connected if and only if both $X_1$ and $X_2$ are. For $r_1,r_2>0$ the \emph{open discus} and the \emph{closed discus} are
\[
\Disc(0;r_1,r_2) := \B(0,r_1)\cross\B(0,r_2),\qquad \conj{\Disc}(0;r_1,r_2) := \conj{\B}(0,r_1)\cross\conj{\B}(0,r_2),
\]
where $\B(0,r)$ and $\conj{\B}(0,r)$ denote the open and closed discs of $\Ci$ centred at $0$. We write $\Disc(0,r)$ when $r_1=r_2=r$. We also denote by $\B^4(0,r)$ the open Euclidean ball of $\BC\simeq\R^4$. By \eqref{eq:norm-idem},
\begin{equation}\label{eq:discus-ball}
\conj{\Disc}(0;r_1,r_2)\subseteq \conj{\B^4}\Big(0,\sqrt{\tfrac{r_1^2+r_2^2}{2}}\Big),
\end{equation}
and the point $r_1\eo+r_2\et$ of the closed discus lies on the boundary of the ball, so that the radius in \eqref{eq:discus-ball} is the best possible.

\subsection{The three conjugations}
The bicomplex algebra has three natural involutive ring automorphisms \cite{RS04}. For $\eta=z_1+z_2\id$, with $\conj{z}$ the usual complex conjugate in $\Ci$,
\[
\eta^{\dagger_1}:=\conj{z_1}+\conj{z_2}\,\id,\qquad
\eta^{\dagger_2}:=z_1-z_2\,\id,\qquad
\eta^{\dagger_3}:=\conj{z_1}-\conj{z_2}\,\id .
\]
They are $\R$-linear, multiplicative, involutive, and $\dagger_3=\dagger_1\circ\dagger_2=\dagger_2\circ\dagger_1$. Their action on the idempotent components was computed in \cite[Proposition 1]{DEO26}: writing $\eta=\gamma_1\eo+\gamma_2\et$,
\begin{equation}\label{eq:conj-idem}
\eta^{\dagger_1}=\conj{\gamma_2}\,\eo+\conj{\gamma_1}\,\et,\qquad
\eta^{\dagger_2}=\gamma_2\,\eo+\gamma_1\,\et,\qquad
\eta^{\dg}=\conj{\gamma_1}\,\eo+\conj{\gamma_2}\,\et .
\end{equation}
Thus $\dg$ is the unique conjugation of $\BC$ that fixes the idempotents and acts as the complex conjugation on each idempotent component, whereas $\dagger_1$ and $\dagger_2$ exchange the idempotent components. Note also that all three conjugations are isometries for the norm \eqref{eq:norm}.

\subsection{The bicomplex Mandelbar polynomial and its decoupling}
Throughout the paper, $p\ge 2$ is a fixed integer. For $c\in\BC$ we consider the bicomplex anti-holomorphic polynomial
\begin{equation}\label{eq:Q}
Q_c(\eta) := \big(\eta^{\dg}\big)^{p}+c,\qquad \eta\in\BC,
\end{equation}
and its complex counterpart, the \emph{Mandelbar polynomial of degree $p$},
\begin{equation}\label{eq:f}
f_c(z) := \conj{z}^{\,p}+c,\qquad z\in\Ci,\ c\in\Ci .
\end{equation}
The iterates are denoted $Q_c^{\circ n}:=Q_c\circ\cdots\circ Q_c$ ($n$ times), $Q_c^{\circ 0}:=\mathrm{id}$, and similarly for $f_c$. The next lemma, which is \cite[Theorem 2]{DEO26} for $p=2$, is the foundation of everything that follows.

\begin{lemma}\label{lem:decoupling}
Let $c=c_1\eo+c_2\et\in\BC$ and $\eta=\gamma_1\eo+\gamma_2\et\in\BC$. Then, for every $n\ge 0$,
\[
Q_c^{\circ n}(\eta) = f_{c_1}^{\circ n}(\gamma_1)\,\eo + f_{c_2}^{\circ n}(\gamma_2)\,\et .
\]
\end{lemma}

\begin{proof}
We proceed by induction on $n$. By \eqref{eq:conj-idem} and \eqref{eq:power}, $(\eta^{\dg})^p=(\conj{\gamma_1}\eo+\conj{\gamma_2}\et)^p=\conj{\gamma_1}^{\,p}\eo+\conj{\gamma_2}^{\,p}\et$, hence
$Q_c(\eta)=(\conj{\gamma_1}^{\,p}+c_1)\eo+(\conj{\gamma_2}^{\,p}+c_2)\et=f_{c_1}(\gamma_1)\eo+f_{c_2}(\gamma_2)\et$. This is the case $n=1$. For the induction step, assume that the statement is true for a positive integer $n$. Then, 
\[ 
    Q_c^{\circ (n + 1)} (\eta ) = Q_c (Q_c^{\circ n} (\eta ) ) = Q_c (f_{c_1}^{\circ n}(\gamma_1)\,\eo + f_{c_2}^{\circ n}(\gamma_2)\,\et ) = f_{c_1} (f_{c_1}^{\circ n}(\gamma_1)) \, \eo + f_{c_2} (f_{c_2}^{\circ n}(\gamma_2)) \, \et 
\]  
and the general case follows. 
\end{proof}

\section{The complex Mandelbar dynamics of degree \texorpdfstring{$p$}{p}}\label{sec:complex}

In this section $c\in\Ci$ and $f_c(z)=\conj{z}^{\,p}+c$. To lighten the notation of this section we identify $\Ci$ with $\C$ and write $\ii$ for $\iu$ when no confusion is possible. We denote by
\begin{equation}\label{eq:defK}
\Kstar{c} := \{\,z\in\C\ :\ (f_c^{\circ n}(z))_{n\ge 0}\ \text{is bounded}\,\}
\end{equation}
the \emph{filled-in Julia set} of $f_c$, and by
\begin{equation}\label{eq:defM}
\Mstar := \{\,c\in\C\ :\ (f_c^{\circ n}(0))_{n\ge 0}\ \text{is bounded}\,\} = \{\,c\in\C : 0\in\Kstar{c}\,\}
\end{equation}
the \emph{Mandelbar set of degree $p$}, also called the \emph{multicorn} of degree $p$ \cite{NS03}. When $p=2$ it is the tricorn. Since $f_c(0)=c$ and since the orbit of a point is bounded if and only if the orbit of its image is bounded, we also have $\Mstar=\{c : c\in\Kstar{c}\}$.

\subsection{Escape radius}
The following result is the conjugate version of the results from \cite[\S3]{CP26}.

\begin{lemma}[Escape radius]\label{lem:escape}
Let $c\in\C$ and $R(c):=\max\{\abs{c},\Rp\}$ with $\Rp:=2^{1/(p-1)}$.
\begin{enumerate}
\item If $\abs{z}>R(c)$, then $\abs{f_c(z)}>\lambda\abs{z}$ with $\lambda:=\abs{z}^{p-1}-1>1$. Consequently, $\abs{f_c^{\circ n}(z)}\ge\lambda^{n}\abs{z}\to\infty$.
\item $\Kstar{c}\subseteq\conj{\B}(0,R(c))$, and $z\in\Kstar{c}$ if and only if $\abs{f_c^{\circ n}(z)}\le R(c)$ for all $n\ge 0$.
\item $\Mstar\subseteq\conj{\B}(0,\Rp)$, and $c\in\Mstar$ if and only if $\abs{f_c^{\circ n}(0)}\le\Rp$ for all $n\ge 0$.
\end{enumerate}
\end{lemma}

\begin{proof}
(1) Let $\abs{z}>R(c)$. Then $\abs{c}<\abs{z}$ and $\abs{z}^{p-1}>\Rp^{\,p-1}=2$, so $\lambda>1$ and
\[
\abs{f_c(z)}=\abs{\conj{z}^{\,p}+c}\ge\abs{z}^p-\abs{c}>\abs{z}^p-\abs{z}=\lambda\abs{z}.
\]
In particular, $\abs{f_c(z)}>\abs{z}>R(c)$, so the same inequality applies to $f_c(z)$ with a factor $\abs{f_c(z)}^{p-1}-1>\lambda$, and by induction $\abs{f_c^{\circ n}(z)}>\lambda^{n}\abs{z}$ for all $n\ge1$.

(2) If $z\in\Kstar{c}$, then no iterate $f_c^{\circ n}(z)$ has modulus larger than $R(c)$; otherwise, (1) applied to that iterate would give an unbounded orbit. Hence $\abs{f_c^{\circ n}(z)}\le R(c)$ for all $n$, and in particular ($n=0$) $z\in\conj{\B}(0,R(c))$. The converse is a consequence of the definition of the set $\Kstar{c}$.

(3) If $\abs{c}>\Rp$, then $R(c)=\abs{c}$ and $f_c^{\circ 2}(0)=f_c(c)=\conj{c}^{\,p}+c$ satisfies $\abs{f_c^{\circ 2}(0)}\ge\abs{c}^p-\abs{c}=\abs{c}(\abs{c}^{p-1}-1)>\abs{c}=R(c)$ because $\abs{c}^{p-1}>2$. By (1) the orbit of $0$ is unbounded, so $c\notin\Mstar$. Thus $\Mstar\subseteq\conj{\B}(0,\Rp)$. If $c\in\Mstar$, then $R(c)=\Rp$ and (2) applied to $z=0$ gives $\abs{f_c^{\circ n}(0)}\le\Rp$ for all $n$. The converse is a consequence of the definition of $\Mstar$.
\end{proof}

\subsection{Symmetries}
The next proposition exhibits the symmetries that leave the multicorns invariant. 

\begin{proposition}[Symmetries of $\Mstar$]\label{prop:sym}
Let $\omega\in\C$ with $\omega^{p+1}=1$. Then $f_{\omega c}(\omega z)=\omega f_c(z)$ and $f_{\conj{c}}(\conj{z})=\conj{f_c(z)}$ for all $z,c\in\C$. Consequently, for every $c\in\C$,
\[
c\in\Mstar\iff \omega c\in\Mstar\iff\conj{c}\in\Mstar,\qquad \Kstar{\omega c}=\omega\Kstar{c},\qquad \Kstar{\conj{c}}=\conj{\Kstar{c}} .
\]
In particular, $\Mstar$ is invariant under the dihedral group of order $2(p+1)$ generated by the rotation through the angle $2\pi/(p+1)$ and the reflection in the real axis.
\end{proposition}

\begin{proof}
Since $\abs{\omega}=1$ we have $\conj{\omega}=\omega^{-1}$ and $\conj{\omega}^{\,p}=\omega^{-p}=\omega\cdot\omega^{-(p+1)}=\omega$. Hence $f_{\omega c}(\omega z)=\conj{\omega z}^{\,p}+\omega c=\omega\conj{z}^{\,p}+\omega c=\omega f_c(z)$. The identity $f_{\conj c}(\conj z)=\conj{f_c(z)}$ is immediate. By induction, $f_{\omega c}^{\circ n}(\omega z)=\omega f_c^{\circ n}(z)$ and $f_{\conj c}^{\circ n}(\conj z)=\conj{f_c^{\circ n}(z)}$, and since multiplication by $\omega$ and complex conjugation preserve moduli, an orbit is bounded if and only if its image is. Taking $z=0$ gives the statements about $\Mstar$, and taking $z$ arbitrary gives those about $\Kstar{c}$.
\end{proof}

\begin{remark}
	The Multibrot set of degree $p$ is invariant only under the dihedral group of order $2(p-1)$ (see \cite{PR15}).
\end{remark}

\subsection{The second iterate and the Fatou--Julia dichotomy}

The map $f_c$ is anti-holomorphic, but its second iterate
\begin{equation}\label{eq:g}
g_c := f_c\circ f_c,\qquad g_c(z) = \conj{\big(\conj{z}^{\,p}+c\big)}^{\,p}+c = \big(z^{p}+\conj{c}\big)^{p}+c,
\end{equation}
is a monic holomorphic polynomial of degree $d:=p^2$. This simple observation, which goes back to \cite{CHRS89,Nak93}, allows us to use the classical theory of polynomial dynamics as presented, e.g., in \cite{Bea91, CG93, Mil06}. We denote by
\[
\mathcal{K}(g_c):=\{z\in\C : (g_c^{\circ k}(z))_{k\ge0}\ \text{is bounded}\}
\]
the filled-in Julia set of the polynomial $g_c$.

\begin{lemma}\label{lem:Kg}
For every $c\in\C$, $\Kstar{c}=\mathcal{K}(g_c)$. Moreover, $f_c(\Kstar{c})\subseteq\Kstar{c}$ and $f_c^{-1}(\Kstar{c})=\Kstar{c}$.
\end{lemma}

\begin{proof}
Since $g_c^{\circ k}=f_c^{\circ 2k}$, the inclusion $\Kstar{c}\subseteq\mathcal{K}(g_c)$ is clear. Conversely, if $(f_c^{\circ 2k}(z))_k$ is bounded, say by $M$, then the odd iterates $f_c^{\circ(2k+1)}(z)=f_c(f_c^{\circ 2k}(z))$ are bounded by $M^p+\abs{c}$, so the whole orbit is bounded. The last two assertions follow from the fact that the orbit of $z$ is bounded if and only if the orbit of $f_c(z)$ is bounded.
\end{proof}

\begin{lemma}[Critical points of $g_c$]\label{lem:crit}
Every critical point of $g_c$ has a bounded $g_c$-orbit if and only if $c\in\Mstar$, and every critical point of $g_c$ has an unbounded $g_c$-orbit if and only if $c\notin\Mstar$.
\end{lemma}

\begin{proof}
From \eqref{eq:g}, $g_c'(z)=p^2\,z^{p-1}\big(z^p+\conj{c}\big)^{p-1}$, which vanishes exactly at $z=0$ and at the roots of $z^p=-\conj{c}$, when $c \neq 0$. If $w^p=-\conj{c}$, then $g_c(w)=(w^p+\conj c)^p+c=c$, and $g_c(0)=\conj{c}^{\,p}+c=f_c(c)=f_c^{\circ 2}(0)$. Both critical values lie on the forward $f_c$-orbit of $0$, namely $0\mapsto c\mapsto f_c^{\circ 2}(0)$. By \cref{lem:Kg}, the $g_c$-orbit of a critical value is bounded if and only if the $f_c$-orbit of $0$ is bounded, i.e.\ if and only if $c\in\Mstar$, and the $g_c$-orbit of a critical point is bounded if and only if the orbit of its image, a critical value, is bounded. The two conclusions follow. When $c = 0$, the only critical point is $z = 0$ and its $g_c$-orbit is also included in the $f_c$-orbit of $0$. The same argument, using \cref{lem:Kg}, gives the result.
\end{proof}

We can now prove the Fatou--Julia dichotomy for the Mandelbar polynomials. We recall that a \emph{Cantor set} is a non-empty compact, perfect and totally disconnected metric space. By a classical theorem of Brouwer (see \cite[Theorem 7.4]{Kec95} or \cite[Theorem 30.3]{Wil70}) all such spaces are homeomorphic to the middle-third Cantor set.

\begin{theorem}[Fatou--Julia dichotomy for $f_c$]\label{thm:FJ-complex}
Let $c\in\C$. Then $\Kstar{c}$ is compact, and exactly one of the following holds.
\begin{enumerate}
\item $0\in\Kstar{c}$, equivalently $c\in\Mstar$; then $\Kstar{c}$ is connected, and its complement $\C\setminus\Kstar{c}$ is connected.
\item $0\notin\Kstar{c}$, equivalently $c\notin\Mstar$; then $\Kstar{c}$ is a Cantor set.
\end{enumerate}
\end{theorem}

\begin{proof}
By \cref{lem:Kg}, $\Kstar{c}=\mathcal{K}(g_c)$ is the filled-in Julia set of a polynomial of degree $p^2\ge4$; it is compact, with connected complement \cite[Lemma 9.4]{Mil06}. By the classical theorem of Fatou and Julia \cite[Theorem 9.5]{Mil06}, $\mathcal{K}(g_c)$ is connected if and only if all the critical points of $g_c$ belong to $\mathcal{K}(g_c)$. 

If all the critical points of $g_c$ escape to infinity, then $\mathcal{K}(g_c)$ coincides with the Julia set $J(g_c)$ and is totally disconnected \cite[\S9]{Mil06}, \cite[Chapter III, \S4]{CG93}. Since a Julia set is compact and perfect by \cite[Corollary 4.14]{Mil06}, $\mathcal{K}(g_c)$ is then a Cantor set. 
Now, by \cref{lem:crit}, the critical points of $g_c$ all belong to $\mathcal{K}(g_c)$ when $c\in\Mstar$, and all escape when $c\notin\Mstar$. Finally, $0\in\Kstar{c}$ if and only if $c\in\Mstar$ by \eqref{eq:defM}.
\end{proof}

\begin{remark}
For $p=2$ the theorem is due to \cite{CHRS89, Nak93}; see also \cite{NS03} for general $p$.
\end{remark}

\begin{proposition}\label{prop:M-compact}
$\Mstar$ is a compact subset of $\C$ with $\Mstar\cap\R=\mathcal{M}^{p}\cap\R$, where $\mathcal{M}^p$ is the Multibrot set of degree $p$. It is connected but not path connected.
\end{proposition}

\begin{proof}
For each $n$, the map $c\mapsto f_c^{\circ n}(0)$ is a polynomial in $c$ and $\conj{c}$, hence continuous, so $E_n:=\{c:\abs{f_c^{\circ n}(0)}\le\Rp\}$ is closed. By \cref{lem:escape}(3), $\Mstar=\bigcap_{n\ge0}E_n$ is closed and bounded, hence compact. For $c\in\R$ the orbit of $0$ is real and $\conj{z}^{\,p}=z^p$, so $f_c$ and $z\mapsto z^p+c$ have the same orbit of $0$. This gives $\Mstar\cap\R=\mathcal{M}^p\cap\R$. Connectedness is a deep result of Nakane \cite{Nak93} ($p=2$) and Nakane--Schleicher \cite{NS03} (all $p\ge2$), obtained by showing that the map $\Phi(c):=\phi_c(c)$, where $\phi_c$ is the B\"ottcher coordinate of $f_c$ (equivalently, of $g_c$; see \cref{subsec:green}), is a real-analytic diffeomorphism of $\C\setminus\Mstar$ onto $\C\setminus\conj{\D}$, where $\D$ is the open unit disc. Later, Hubbard and Schleicher \cite{HS14} proved that $\Mstar$ is not path connected.
\end{proof}

\subsection{Green function and B\"ottcher coordinate}\label{subsec:green}

We recall the classical facts about the polynomial $g_c := f_c \circ f_c$ of degree $d=p^2$ that we shall use; see \cite[\S9]{Mil06} and \cite[Chapter III]{CG93}. There is a \emph{B\"ottcher coordinate} $\phi_c$, a conformal map defined on a neighbourhood of $\infty$, such that $\phi_c(g_c(z))=\phi_c(z)^{d}$ and $\phi_c(z)/z\to1$ as $z\to\infty$. The \emph{Green function} of $\mathcal{K}(g_c)$ is
\begin{equation}\label{eq:green-g}
G_c(z) := \lim_{k\to\infty}\frac{\log^{+}\abs{g_c^{\circ k}(z)}}{d^{\,k}},\qquad z\in\C,
\end{equation}
where $\log^{+}=\max\{\log,0\}$. It is continuous on $\C$, vanishes exactly on $\mathcal{K}(g_c)$, is harmonic and positive on $\C\setminus\mathcal{K}(g_c)$, satisfies $G_c\circ g_c=d\,G_c$, $G_c(z)=\log\abs{z}+o(1)$ as $z\to\infty$, and $G_c=\log\abs{\phi_c}$ wherever $\phi_c$ is defined. When $\mathcal{K}(g_c)$ is connected, $\phi_c$ extends to a conformal isomorphism $\phi_c:\C\setminus\mathcal{K}(g_c)\to\C\setminus\conj{\D}$, and then $G_c=\log\abs{\phi_c}$ on $\C\setminus\mathcal{K}(g_c)$ \cite[Theorem 9.5]{Mil06}. Since $\mathcal{K}(g_c)=\Kstar{c}$ (\cref{lem:Kg}), $G_c$ is also the Green function of $\Kstar{c}$. The following lemma expresses the Green function of $\Kstar{c}$ directly in terms of the anti-holomorphic dynamics of $f_c$.

\begin{lemma}[Green function along the orbit]\label{lem:green-f}
Let $c\in\C$, $z_0\in\C\setminus\Kstar{c}$ and $z_n:=f_c^{\circ n}(z_0)$. Then
\begin{enumerate}
\item $G_c(f_c(z))=p\,G_c(z)$ for all $z\in\C$;
\item $G_c(z_0)=\lim_{n\to\infty}p^{-n}\log\abs{z_n}$, the convergence being uniform on compact subsets of $\C\setminus\Kstar{c}$.
\end{enumerate}
\end{lemma}

\begin{proof}
We start by showing (2). Let $K$ be a compact subset of $\C\setminus\Kstar{c}$ and fix $\rho_0>R(c)$ with $\abs{c}\le\rho_0^{\,p}/2$. Every $z\in K$ has an iterate of modulus larger than $\rho_0$ by \cref{lem:escape}(2), and once an iterate exceeds $R(c)$ the moduli increase by \cref{lem:escape}(1). Therefore, for each $z \in K$, there exists an $m \in \mathbb{N}$ such that $|f_c^{\circ m} (z)| > 2 \rho_0$. By continuity of the iterates and compactness of $K$ there is $n_0$ such that $\abs{f_c^{\circ n}(z)}>\rho_0$ for all $z\in K$ and all $n\ge n_0$. For $\abs{w}\ge\rho_0$ we have $\abs{c/\conj{w}^{\,p}}\le1/2$ and therefore, using $\abs{\log\abs{1+x}}\le2\abs{x}$ for $\abs{x}\le1/2$,
\begin{equation}\label{eq:logstep}
\Big|\log\abs{f_c(w)}-p\log\abs{w}\Big| = \Big|\log\Big|1+\frac{c}{\conj{w}^{\,p}}\Big|\Big| \le \frac{2\abs{c}}{\abs{w}^{p}} .
\end{equation}
Put $u_n(z):=p^{-n}\log\abs{f_c^{\circ n}(z)}$. For $z\in K$ and $n\ge n_0$, \eqref{eq:logstep} gives 
\[ 
\abs{u_{n+1}(z)-u_n(z)}\le p^{-(n+1)}\,2\abs{c}\rho_0^{-p},
\]
which is summable. Hence $(u_n)$ converges uniformly on $K$. Along the even indices $u_{2k}(z)=d^{-k}\log\abs{g_c^{\circ k}(z)}$, so the limit is $G_c(z)$ by \eqref{eq:green-g}. This proves (2).

To prove (1) notice that $u_n(f_c(z))=p\,u_{n+1}(z)$. Letting $n\to\infty$ gives (1) on $\C\setminus\Kstar{c}$. On $\Kstar{c}$ both sides vanish since $\Kstar{c} = \mathcal{K} (g_c)$ by \cref{lem:Kg}.
\end{proof}

\cref{lem:green-f} could be used to develop distance estimates for filled-in Julia sets. We do not pursue this here and focus instead on the Mandelbar set.

\subsection{A lower bound for the distance to the Mandelbar set}\label{subsec:DE-mandelbar}

We denote by $\dist(z,X):=\inf\{\abs{z-w}:w\in X\}$ the distance from $z$ to a non-empty set $X\subseteq\C$. For the Mandelbrot and Multibrot sets, the two-sided distance estimate 
\[
    \frac{\sinh G}{2e^G\abs{G'}} < \dist(c,\mathcal{M}^p) < \frac{2\sinh G}{\abs{G'}}
\]
with $G(c)=G_c(c)$ is obtained from a Schwarz--Koebe argument applied to the conformal isomorphism $\Phi:\C\setminus\mathcal{M}^p\to\C\setminus\conj{\D}$, $\Phi(c)=\phi_c(c)$, of Douady and Hubbard \cite{DH82}; see also \cite{BPR19}. For the Mandelbar sets this argument is not available: the corresponding map $\Phi(c)=\phi_c(c)$ is a real-analytic diffeomorphism of $\C\setminus\Mstar$ onto $\C\setminus\conj{\D}$ \cite{Nak93, NS03}, but it is not holomorphic, because $c\mapsto f_c^{\circ n}(c)$ is a polynomial in $c$ and $\conj{c}$ (for instance $f_c(c)=\conj{c}^{\,p}+c$), and the Schwarz lemma and the Koebe theorem do not hold for general real-analytic diffeomorphisms. For the same reason the function $c\mapsto G_c(0)$, although real-analytic on $\C\setminus\Mstar$, is in general not harmonic there. We therefore use a different, elementary, argument: we control the orbit of $0$ under $f_{c}$ for all $c$ in a disc around a given parameter $c_0\in\C\setminus\Mstar$ by a majorant sequence.

Let $c_0\in\C\setminus\Mstar$ and let $z_n:=f_{c_0}^{\circ n}(0)$ be the orbit of $0$. By \cref{lem:escape}(3) there is an integer $N\ge1$ with $\abs{z_N}>\Rp$. For $\rho\ge0$ define the majorant sequence $(\varepsilon_n(\rho))_{0\le n\le N}$ by
\begin{equation}\label{eq:majorant}
\varepsilon_0(\rho):=0,\qquad \varepsilon_{n+1}(\rho):=p\,\big(\abs{z_n}+\varepsilon_n(\rho)\big)^{p-1}\varepsilon_n(\rho)+\rho .
\end{equation}
Each $\varepsilon_n(\rho)$ is a polynomial in $\rho$ with non-negative coefficients, $\varepsilon_n(0)=0$, and $\rho\mapsto\varepsilon_n(\rho)$ is continuous and strictly increasing for $n\ge1$.

\begin{theorem}\label{thm:DE-mandelbar}
Let $c_0\in\C\setminus\Mstar$, $z_n=f_{c_0}^{\circ n}(0)$, and let $N\ge1$ satisfy $\abs{z_N}>\Rp$. If $\rho>0$ is such that
\begin{equation}\label{eq:cert-cond}
\varepsilon_N(\rho)<\abs{z_N}-\Rp,
\end{equation}
then $\conj{\B}(c_0,\rho)\cap\Mstar=\emptyset$. Consequently
\begin{equation}\label{eq:rhoN}
\dist(c_0,\Mstar)\ \ge\ \rho_N(c_0):=\sup\{\rho\ge0:\ \varepsilon_N(\rho)<\abs{z_N}-\Rp\}>0,
\end{equation}
and $\rho_N(c_0)$ is the unique solution of the equation $\varepsilon_N(\rho)=\abs{z_N}-\Rp$.
\end{theorem}

The number $\rho_N(c_0)$ is computed by bisection on $\rho$, each evaluation of $\varepsilon_N(\rho)$ costing at most $pN$ real multiplications. The following corollary gives an explicit formula, at the price of a factor $e$.

\begin{corollary}[Explicit lower bound]\label{cor:DE-explicit}
Let $c_0\in\C\setminus\Mstar$, $z_n=f_{c_0}^{\circ n}(0)$, and let $N\ge1$ satisfy $\abs{z_N}>\Rp$. Define $\Lambda_0:=0$, $\Lambda_{n+1}:=p\abs{z_n}^{p-1}\Lambda_n+1$, and $S_N:=\sum_{n=1}^{N-1}\Lambda_n/\abs{z_n}$ (with $S_1:=0$ and $1/0:=+\infty$). Then $z_n\ne0$ for all $n\ge1$ and
\begin{equation}\label{eq:explicit}
\dist(c_0,\Mstar)\ \ge\ \rho_N(c_0)\ \ge\ \min\Big\{\frac{\abs{z_N}-\Rp}{e\,\Lambda_N},\ \frac{1}{e\,(p-1)\,S_N}\Big\} .
\end{equation}
Moreover, $\rho_N(c_0)\le(\abs{z_N}-\Rp)/\Lambda_N$.
\end{corollary}

\begin{remark}\label{rem:practical}
(a) Any $N$ with $\abs{z_N}>\Rp$ may be used, and the bounds for different $N$ may be combined by taking their maximum. In practice one takes $N$ equal to the first escape time or slightly larger: for $n$ beyond the escape time, $\abs{z_{n+1}}\approx\abs{z_n}^p$ and $\Lambda_{n+1}\approx p\abs{z_n}^{p-1}\Lambda_n$, so the ratio $(\abs{z_n}-\Rp)/\Lambda_n$ eventually decreases like $p^{-n}$.

(b) The proofs of \cref{thm:DE-mandelbar} and \cref{cor:DE-explicit} are gathered in Appendix \ref{app:proofs}.
\end{remark}

\section{The bicomplex Mandelbar sets and filled-in Julia sets}\label{sec:bicomplex}

We introduce the bicomplex Mandelbar sets and filled-in Julia sets in the following definition. 
\begin{definition}
Let $p\ge2$ and $Q_c(\eta)=(\eta^{\dg})^p+c$ as in \eqref{eq:Q}. The \emph{bicomplex Mandelbar set of degree $p$} is
\[
\Mstartwo:=\{\,c\in\BC\ :\ (Q_c^{\circ n}(0))_{n\ge0}\ \text{is bounded}\,\},
\]
and, for $c\in\BC$, the \emph{bicomplex filled-in Julia set} of $Q_c$ is
\[
\Kstartwo{c}:=\{\,\eta\in\BC\ :\ (Q_c^{\circ n}(\eta))_{n\ge0}\ \text{is bounded}\,\}.
\]
\end{definition}

For $p=2$, $\Mstartwo$ is the set $\mathcal{BM}^{\dagger_3}$ of \cite{DEO26}. Throughout this section $c=c_1\eo+c_2\et$ and $\eta=\gamma_1\eo+\gamma_2\et$ denote the idempotent representations of $c$ and $\eta$.

\subsection{Product structure, compactness and symmetries}
We start with a result expressing basic properties of the bicomplex Mandelbar set.

\begin{theorem}\label{thm:product}
Let $c\in\BC$. Then
\begin{enumerate}
\item $\Kstartwo{c}=\Kstar{c_1}\cross\Kstar{c_2}$ and $\Mstartwo=\Mstar\cross\Mstar$;
\item $\Kstartwo{c}$ and $\Mstartwo$ are compact subsets of $\BC$;
\item $\Mstartwo\cap\Ci=\Mstar$ and, for $c\in\Ci$, $\Kstartwo{c}\cap\Ci=\Kstar{c}$;
\item $\Mstartwo$ is connected but not path connected.
\end{enumerate}
\end{theorem}

\begin{proof}
(1) By \cref{lem:decoupling} and \eqref{eq:norm-idem}, the sequence $(Q_c^{\circ n}(\eta))_n$ is bounded if and only if both $(f_{c_1}^{\circ n}(\gamma_1))_n$ and $(f_{c_2}^{\circ n}(\gamma_2))_n$ are bounded, that is, if and only if $\gamma_1\in\Kstar{c_1}$ and $\gamma_2\in\Kstar{c_2}$. Taking $\eta=0$, i.e.\ $\gamma_1=\gamma_2=0$, gives $c\in\Mstartwo$ if and only if $c_1,c_2\in\Mstar$.
(2) follows from (1), the compactness of $\Kstar{c}$ and $\Mstar$ (\cref{thm:FJ-complex,prop:M-compact}) and the fact that $\Gamma$ in \eqref{eq:Gamma} is a homeomorphism.
(3) A number $c\in\Ci$ has idempotent components $c_1=c_2=c$, so $c\in\Mstartwo$ if and only if $c\in\Mstar$. The same argument applies to $\eta\in\Ci$ to show that $\Kstartwo{c}\cap \Ci = \Kstar{c}$, when $c \in \Ci$.
(4) $\Mstartwo$ is homeomorphic to $\Mstar\times\Mstar$, and a product of two spaces is connected (resp.\ path connected) if and only if both factors are. Now $\Mstar$ is connected \cite{Nak93,NS03} and not path connected \cite{HS14}.
\end{proof}

\begin{proposition}[Symmetries]\label{prop:sym-bc}
Let $\omega_1,\omega_2\in\Ci$ with $\omega_1^{p+1}=\omega_2^{p+1}=1$ and let $\omega:=\omega_1\eo+\omega_2\et$. Then, for all $c,\eta\in\BC$ and $k\in\{1,2,3\}$,
\[
Q_{\omega c}(\omega\eta)=\omega\,Q_c(\eta),\qquad Q_{c^{\dagger_k}}(\eta^{\dagger_k})=\big(Q_c(\eta)\big)^{\dagger_k}.
\]
Consequently, $\Mstartwo$ is invariant under $c\mapsto\omega c$ and under the three conjugations, and $\Kstartwo{\omega c}=\omega\Kstartwo{c}$, $\Kstartwo{c^{\dagger_k}}=(\Kstartwo{c})^{\dagger_k}$.
\end{proposition}

\begin{proof}
In idempotent coordinates, $\omega c=\omega_1c_1\eo+\omega_2c_2\et$ and $\omega\eta=\omega_1\gamma_1\eo+\omega_2\gamma_2\et$, so the first identity is \cref{prop:sym} applied to each component. For the conjugations: $\dagger_k$ is a ring automorphism commuting with $\dg$ (the three conjugations commute), hence $Q_{c^{\dagger_k}}(\eta^{\dagger_k})=((\eta^{\dagger_k})^{\dg})^p+c^{\dagger_k}=((\eta^{\dg})^{\dagger_k})^p+c^{\dagger_k}=((\eta^{\dg})^p+c)^{\dagger_k}$. By induction the identities hold for all iterates. Since $\eta\mapsto\omega\eta$ (note $\norm{\omega\eta}=\norm{\eta}$ by \eqref{eq:norm-idem}) and the conjugations are isometries of $\BC$, an orbit is bounded if and only if its image is, and the statements follow.
\end{proof}

\subsection{Divergence layers}

The following theorem is what justifies drawing $\Mstartwo$ with the escape-time algorithm.

\begin{theorem}[Divergence layers]\label{thm:layers}
Let $p\ge2$ and $\Rp=2^{1/(p-1)}$.
\begin{enumerate}
\item $\Mstartwo\subseteq\conj{\Disc}(0,\Rp)\subseteq\conj{\B^4}(0,\Rp)$, and $c\in\Mstartwo$ if and only if $\norm{Q_c^{\circ n}(0)}\le\Rp$ for all $n\ge0$.
\item For $N\ge1$ let $E_N:=\{c\in\BC:\ \norm{Q_c^{\circ n}(0)}\le\Rp\ \text{for } 1\le n\le N\}$. The sets $E_N$ are compact, $E_{N+1}\subseteq E_N$, $\bigcap_{N\ge1}E_N=\Mstartwo$, and $E_N\to\Mstartwo$ in the Hausdorff metric as $N\to\infty$.
\end{enumerate}
\end{theorem}

\begin{proof}
(1) By \cref{thm:product}(1) and \cref{lem:escape}(3), $\Mstartwo=\Mstar\cross\Mstar\subseteq\conj{\B}(0,\Rp)\cross\conj{\B}(0,\Rp)=\conj{\Disc}(0,\Rp)$, and $\conj{\Disc}(0,\Rp)\subseteq\conj{\B^4}(0,\Rp)$ by \eqref{eq:discus-ball}. If $c\in\Mstartwo$, then $c_1,c_2\in\Mstar$, so $\abs{f_{c_i}^{\circ n}(0)}\le\Rp$ for all $n$ by \cref{lem:escape}(3), and \cref{lem:decoupling} and \eqref{eq:norm-idem} give $\norm{Q_c^{\circ n}(0)}\le\Rp$ for all $n$. Conversely, if $\norm{Q_c^{\circ n}(0)}\le\Rp$ for all $n$, the orbit of $0$ is bounded and $c\in\Mstartwo$ by definition.

(2) Each $E_N$ is a finite intersection of closed sets (the maps $c\mapsto Q_c^{\circ n}(0)$ are continuous, being polynomials in the real coordinates of $c$), and is bounded because $n=1$ gives $\norm{c}\le\Rp$. Hence $E_N$ is compact, and clearly $E_{N+1}\subseteq E_N$ and $\bigcap_NE_N=\Mstartwo$ by (1). Finally, let $\varepsilon>0$. If $\sup_{c\in E_N}\dist(c,\Mstartwo)\ge\varepsilon$ for infinitely many $N$, pick $c_N\in E_N$ with $\dist(c_N,\Mstartwo)\ge\varepsilon$. By compactness of $E_1$ a subsequence converges to some $c^*$, which belongs to every $E_{N_0}$ because $c_N\in E_{N_0}$ for $N\ge N_0$ and $E_{N_0}$ is closed. Hence $c^* \in \Mstartwo$, contradicting $\dist(c^*,\Mstartwo)\ge\varepsilon$. Since $\Mstartwo\subseteq E_N$, this proves the Hausdorff convergence.
\end{proof}

\begin{definition}[Divergence layers]
Put $E_0:=\BC$. For $N\ge1$, the $N$-th \emph{divergence layer} of $\Mstartwo$ is $L_N:=E_{N-1}\setminus E_N$, the set of parameters whose orbit of $0$ leaves the closed ball $\conj{\B^4}(0,\Rp)$ exactly at time $N$.
\end{definition}

Colouring each layer according to $N$ produces the familiar pictures of the divergence layers to infinity \cite{Roc00}.

\subsection{The bicomplex Fatou--Julia theorem}

Following \cite{Roc03}, we define the \emph{basin of attraction of infinity} and the \emph{strong basin of attraction of infinity} of $Q_c$ as
\[
A_{2,c}(\infty):=\BC\setminus\Kstartwo{c},\qquad
SA_{2,c}(\infty):=\big(\Ci\setminus\Kstar{c_1}\big)\cross\big(\Ci\setminus\Kstar{c_2}\big).
\]
By \cref{thm:product}(1), $SA_{2,c}(\infty)\subseteq A_{2,c}(\infty)$, and $A_{2,c}(\infty)$ is the set of $\eta$ for which at least one idempotent component of $Q_c^{\circ n}(\eta)$ tends to infinity, whereas $SA_{2,c}(\infty)$ is the set of $\eta$ for which both do. A \emph{Cantor set in $\R^4$} is a subset of $\BC\simeq\R^4$ which is compact, perfect and totally disconnected.

\begin{theorem}[Fatou--Julia theorem in $\BC$]\label{thm:FJ-bicomplex}
Let $p\ge2$ and $c\in\BC$. Then
\begin{enumerate}
\item $0\in\Kstartwo{c}$ $\iff$ $c\in\Mstartwo$ $\iff$ $\Kstartwo{c}$ is connected;
\item $0\in SA_{2,c}(\infty)$ $\iff$ $\Kstartwo{c}$ is a Cantor set in $\R^4$;
\item $0\in A_{2,c}(\infty)\setminus SA_{2,c}(\infty)$ $\iff$ $\Kstartwo{c}$ is disconnected but not totally disconnected.
\end{enumerate}
\end{theorem}

\begin{proof}
Recall that $\Kstartwo{c}=\Kstar{c_1}\cross\Kstar{c_2}=\Gamma(\Kstar{c_1}\times\Kstar{c_2})$ with $\Gamma$ a homeomorphism, and that $0=0\eo+0\et$.

(1) The first equivalence is the definition of $\Mstartwo$. By \cref{thm:product}(1), $c\in\Mstartwo$ if and only if $c_1,c_2\in\Mstar$, if and only if $\Kstar{c_1}$ and $\Kstar{c_2}$ are both connected (\cref{thm:FJ-complex}), if and only if $\Kstar{c_1}\times\Kstar{c_2}$, hence $\Kstartwo{c}$, is connected.

(2) We have $0\in SA_{2,c}(\infty)$ if and only if $0\notin\Kstar{c_1}$ and $0\notin\Kstar{c_2}$, if and only if both $\Kstar{c_1}$ and $\Kstar{c_2}$ are Cantor sets (\cref{thm:FJ-complex}). A product of two Cantor sets is compact, perfect and totally disconnected, hence a Cantor set, so $\Kstartwo{c}$ is a Cantor set in $\R^4$. Conversely, suppose $\Kstartwo{c}$ is a Cantor set. In particular, it is totally disconnected. If $A\subseteq\Kstar{c_1}$ is connected and $b\in\Kstar{c_2}$, then $A\times_e \{b\}$ is a connected subset of $\Kstar{c_1}\times_e \Kstar{c_2}$. It must then be a singleton because $\Kstartwo{c}$ is totally disconnected. Hence every connected component of $\Kstar{c_1}$ is a singleton. Similarly, every connected component of $\Kstar{c_2}$ is a singleton. Since $\Kstar{c_l} = \mathcal{K} (g_{c_l})$ for $l = 1, 2$ and the filled-in Julia set of a polynomial is infinite and non-empty \cite[\S4]{Mil06}, $\Kstar{c_1}$ and $\Kstar{c_2}$ are totally disconnected, hence not connected. By \cref{thm:FJ-complex}, $0 \not\in \Kstar{c_1}$ and $0 \not\in \Kstar{c_2}$ and therefore $0 \in SA_{2, c} (\infty)$.

(3) Assume that $0 \in A_{2, c} (\infty ) \backslash SA_{2, c} (\infty )$. 
Then, one of the following situations occurs: either $0 \not\in \Kstar{c_1}$ and $0 \in \Kstar{c_2}$, or $0 \in \Kstar{c_1}$ and $0 \not\in \Kstar{c_2}$. 
In the first case, $\Kstar{c_1}$ is not connected and therefore $\Kstartwo{c}$ is disconnected. 
However, $\Kstar{c_2}$ is connected and, for some $a \in \Kstar{c_1}$, $\{ a \} \times_e \Kstar{c_2}$ is a connected component of $\Kstartwo{c}$ with more than one point, hence $\Kstartwo{c}$ is disconnected but not totally disconnected. 
We arrive at the same conclusion in the second case. 
Conversely, suppose $\Kstartwo{c}$ is disconnected but not totally disconnected and assume that $0 \not\in A_{2, c} (\infty ) \backslash SA_{2, c} (\infty )$. Then, either $0 \not\in A_{2, c} (\infty )$, so $\Kstartwo{c}$ is connected by (1), or $0 \in SA_{2, c} (\infty )$, so it is totally disconnected by (2). In both cases, we have a contradiction. Hence, $0 \in A_{2, c} (\infty ) \backslash SA_{2, c} (\infty)$. 
\end{proof}

\begin{remark}
As in \cite{Roc03}, the three cases can be read off the divergence layers of $\Mstartwo$: case (1) occurs exactly for parameters inside $\Mstartwo$; for parameters in a divergence layer, case (2) or (3) occurs according to whether both idempotent components $c_1,c_2$ lie outside $\Mstar$ or only one of them does.
\end{remark}

\subsection{Distance estimation in \texorpdfstring{$\BC$}{BC}}

Recall that $\dist(\eta,X)$ denotes the distance from $\eta\in\BC$ to a non-empty set $X\subseteq\BC$, computed with the Euclidean norm \eqref{eq:norm}. The next result is the bicomplex version of \cite[Theorem 10]{BPR19} (see also \cite{MR05}).

\begin{theorem}[Distance to a $\BC$-Cartesian product]\label{thm:dist-product}
Let $X_1,X_2\subseteq\Ci$ be non-empty compact sets, $X:=X_1\cross X_2$ and $\eta=\gamma_1\eo+\gamma_2\et\in\BC$. Then
\begin{equation}\label{eq:dist-product}
\dist(\eta,X)=\sqrt{\frac{\dist(\gamma_1,X_1)^2+\dist(\gamma_2,X_2)^2}{2}} .
\end{equation}
\end{theorem}

\begin{proof}
For $\zeta=\delta_1\eo+\delta_2\et\in X$, \eqref{eq:norm-idem} gives $\norm{\zeta-\eta}^2=\tfrac12(\abs{\delta_1-\gamma_1}^2+\abs{\delta_2-\gamma_2}^2)\ge\tfrac12(\dist(\gamma_1,X_1)^2+\dist(\gamma_2,X_2)^2)$, so the left-hand side of \eqref{eq:dist-product} is at least the right-hand side. By compactness there are $\delta_i^*\in X_i$ with $\abs{\delta_i^*-\gamma_i}=\dist(\gamma_i,X_i)$. Setting $\zeta^*:=\delta_1^*\eo+\delta_2^*\et\in X$ realizes equality.
\end{proof}

Combining \cref{thm:dist-product} with the results of \cref{subsec:DE-mandelbar} we obtain a lower bound for the distance to the bicomplex Mandelbar set. We state it in the form used by the ray-marching algorithm of \cref{sec:slices}.

\begin{theorem}[Lower bound for the distance to $\Mstartwo$]\label{thm:DE-mandelbar-bc}
Let $c=c_1\eo+c_2\et\in\BC\setminus\Mstartwo$. For $i=1,2$ let $\rho_{N_i}(c_i)$ be the radius of \cref{thm:DE-mandelbar} if $c_i\notin\Mstar$, and $\rho_{N_i}(c_i):=0$ if $c_i\in\Mstar$. Then
\begin{equation}\label{eq:DE-mandelbar-bc}
\dist(c,\Mstartwo)\ =\ \sqrt{\frac{\dist(c_1,\Mstar)^2+\dist(c_2,\Mstar)^2}{2}}\ \ge\ \sqrt{\frac{\rho_{N_1}(c_1)^2+\rho_{N_2}(c_2)^2}{2}}\ >\ 0,
\end{equation}
and the same inequality holds with $\rho_{N_i}(c_i)$ replaced by the explicit radii of \cref{cor:DE-explicit}.
\end{theorem}

\begin{proof}
This is \cref{thm:dist-product} with $X_1=X_2=\Mstar$ (compact by \cref{prop:M-compact}), combined with \cref{thm:DE-mandelbar} and \cref{cor:DE-explicit}. Since $c\notin\Mstartwo=\Mstar\cross\Mstar$, at least one $c_i$ lies outside $\Mstar$, which gives the strict inequality.
\end{proof}

\section{Three-dimensional slices and the Anti-Tetrabrot}\label{sec:slices}

The set $\Mstartwo$ lives in $\BC\simeq\R^4$. As in \cite{BPR19, GPR09, Roc00}, we visualize it through its intersections with three-dimensional real subspaces spanned by three of the units $1,\iu,\id,\jj$. We define the subspace
\[
\mathbb{T}:=\spanR\{1,\iu,\id\}=\{x_1+x_2\iu+x_3\id : x_1,x_2,x_3\in\R\},
\]
which contains the two complex planes $\Ci$ and $\C(\id):=\{x+y\id : x,y\in\R\}$, intersecting along the real axis. For $c=x_1+x_2\iu+x_3\id\in\mathbb{T}$, \eqref{eq:idem} gives (take $z_1=x_1+x_2\iu$, $z_2=x_3$)
\begin{equation}\label{eq:slice-idem}
c_1=x_1+(x_2-x_3)\iu,\qquad c_2=x_1+(x_2+x_3)\iu ,
\end{equation}
so that $\mathbb{T}=\{c\in\BC:\Real c_1=\Real c_2\}$, and $c_1-c_2=-2x_3\iu$ is purely imaginary. We identify $\mathbb{T}$ with $\R^3$ and denote by $\B^3(0,r)$ the open Euclidean ball of $\mathbb{T}\simeq\R^3$.

\begin{definition}[Anti-Tetrabrot]\label{def:antitetrabrot}
The \emph{Anti-Tetrabrot of degree $p$} is the principal three-dimensional slice of the bicomplex Mandelbar set of degree $p$:
\[
\Tstar:=\Mstartwo\cap\mathbb{T}=\{\,c=x_1+x_2\iu+x_3\id\ :\ (Q_c^{\circ n}(0))_{n\ge0}\ \text{is bounded}\,\}.
\]
For $p=2$ we simply call $\mathcal{T}^{*}:=\mathcal{T}^{*}_{2}$ the \emph{Anti-Tetrabrot}.
\end{definition}

Recall that the \emph{Tetrabrot} \cite{Roc00} is the corresponding slice $\mathcal{T}:=\mathcal{M}_2^{2}\cap\mathbb{T}$ of the bicomplex Mandelbrot set $\mathcal{M}_2^2=\{c\in\BC:(P_c^{\circ n}(0))_n\text{ bounded}\}$, $P_c(\eta)=\eta^2+c$, and that $\mathcal{T}=\bigcup_{y\in\R}\{[(\mathcal{M}-y\iu)\cap(\mathcal{M}+y\iu)]+y\id\}$ \cite[Lemma 3]{Roc00}. Its degree-$p$ versions $\mathcal{T}^{p}=\mathcal{M}^p_2\cap\mathbb{T}$ were studied in \cite{BPR19, PR15}. The next theorem shows that $\Tstar$ is built from $\Mstar$ exactly as $\mathcal{T}^{p}$ is built from $\mathcal{M}^p$.

\begin{theorem}\label{thm:antitetrabrot}
Let $p\ge2$ and $m:=\max\{\Imag c: c\in\Mstar\}$, so that $0<m\le\Rp$. Then
\begin{enumerate}
\item $\Tstar=\{x_1+x_2\iu+x_3\id : x_1+(x_2-x_3)\iu\in\Mstar\ \text{and}\ x_1+(x_2+x_3)\iu\in\Mstar\}$;
\item $\displaystyle \Tstar=\bigcup_{y\in[-m,m]}\Big\{\big[(\Mstar-y\iu)\cap(\Mstar+y\iu)\big]+y\id\Big\}$, and each set in this union is non-empty;
\item $\Tstar\cap\Ci=\Mstar$ and $\Tstar\cap\C(\id)=\{x_1+x_3\id: x_1+x_3\iu\in\Mstar\}$: the Anti-Tetrabrot contains two perpendicular copies of the Mandelbar set, and $\Tstar\cap\R=\Mstar\cap\R=\mathcal{M}^p\cap\R$;
\item $\Tstar$ is compact, $\Tstar\subseteq\conj{\B^3}(0,\Rp)$, $\Tstar=\bigcap_{N}(E_N\cap\mathbb{T})$ with $E_N$ the sets of \cref{thm:layers}(2), and $E_N\cap\mathbb{T}\to\Tstar$ in the Hausdorff metric of $\R^3$ as $N\to\infty$.
\end{enumerate}
\end{theorem}

\begin{proof}
(1) is \cref{thm:product}(1) together with \eqref{eq:slice-idem}. For (2), write $w:=x_1+x_2\iu$ and $y:=x_3$. By (1), $c=w+y\id\in\Tstar$ if and only if $w-y\iu\in\Mstar$ and $w+y\iu\in\Mstar$, if and only if $w\in(\Mstar+y\iu)\cap(\Mstar-y\iu)$. This gives the union over $y\in\R$. If $\abs{y}>m$, the sets $\Mstar+y\iu$ and $\Mstar-y\iu$ are disjoint, since their imaginary parts lie in $[-m+y,m+y]$ and $[-m-y,m-y]$ respectively. Hence, the union can be restricted to $[-m,m]$. Conversely, for $y\in[-m,m]$ the intersection is non-empty: $m$ is attained at some $c^*\in\Mstar$ (compactness), $\conj{c^*}\in\Mstar$ by \cref{prop:sym}, and since $\Mstar$ is connected \cite{Nak93,NS03}, its image under the continuous map $\Imag$ is an interval containing $[-m,m]$. Therefore there is $x+y\iu\in\Mstar$ with $x\in\R$, and then $x-y\iu=\conj{x+y\iu}\in\Mstar$, so $x\in(\Mstar-y\iu)\cap(\Mstar+y\iu)$. The value $m$ is positive because $\Mstar$ is not contained in the real axis (it contains a neighbourhood of $0$, as $\abs{f_c^{\circ n}(0)}\le 2\abs{c}$ for all $n$ when $\abs c\le 1/4$, say) and $m\le\Rp$ by \cref{lem:escape}(3).
(3) Taking $y=0$ in (2) gives $\Tstar\cap\Ci=\Mstar$; taking $x_2=0$ in (1) gives $x_1+x_3\id\in\Tstar$ if and only if $x_1-x_3\iu$ and $x_1+x_3\iu$ belong to $\Mstar$, if and only if $x_1+x_3\iu\in\Mstar$ by \cref{prop:sym}. The real slice is \cref{prop:M-compact}.
(4) follows from \cref{thm:layers}, since $\mathbb{T}$ is a closed subspace on which the norm of $\BC$ restricts to the Euclidean norm of $\R^3$; the Hausdorff convergence of $E_N\cap\mathbb{T}$ to $\Tstar=\bigcap_N(E_N\cap\mathbb{T})$ is proved exactly as in \cref{thm:layers}(2).
\end{proof}

\subsection{Ray marching the Anti-Tetrabrot}

Ray marching (or sphere tracing) \cite{HSK89, PS88, DKS02} renders a compact set $S\subset\R^3$ from a lower bound $\delta(x)\le\dist(x,S)$: starting from the camera, a ray $x(t)=o+tv$ ($\norm{v}=1$) is advanced by the step $\delta(x(t))$, which by construction never crosses $S$, until the step becomes smaller than a prescribed tolerance $\tau$, in which case the point is drawn, or until the ray leaves a bounding ball, in which case it is discarded. The following theorem provides the required lower bound for $S=\Tstar$.

\begin{theorem}\label{thm:step}
Let $c=x_1+x_2\iu+x_3\id\in\mathbb{T}\setminus\Tstar$ with idempotent components \eqref{eq:slice-idem}, and let $\delta(c):=\sqrt{(\rho_{N_1}(c_1)^2+\rho_{N_2}(c_2)^2)/2}$ be the lower bound of \cref{thm:DE-mandelbar-bc} (or its explicit version from \cref{cor:DE-explicit}). Then $\delta(c)>0$ and the open ball of $\R^3$ centred at $c$ with radius $\delta(c)$ does not meet $\Tstar$:
\[
\dist_{\R^3}(c,\Tstar)\ \ge\ \dist(c,\Mstartwo)\ \ge\ \delta(c) .
\]
\end{theorem}

\begin{proof}
Since $\Tstar\subseteq\Mstartwo$, we have $\dist(c,\Tstar)\ge\dist(c,\Mstartwo)$, and the distances in $\mathbb{T}\simeq\R^3$ are computed with the restriction of the norm \eqref{eq:norm}, which is the Euclidean norm of $\R^3$. \Cref{thm:DE-mandelbar-bc} gives $\dist(c,\Mstartwo)\ge\delta(c)>0$.
\end{proof}

\begin{figure}[htbp]
    \centering
    \includegraphics[width=0.75\linewidth]{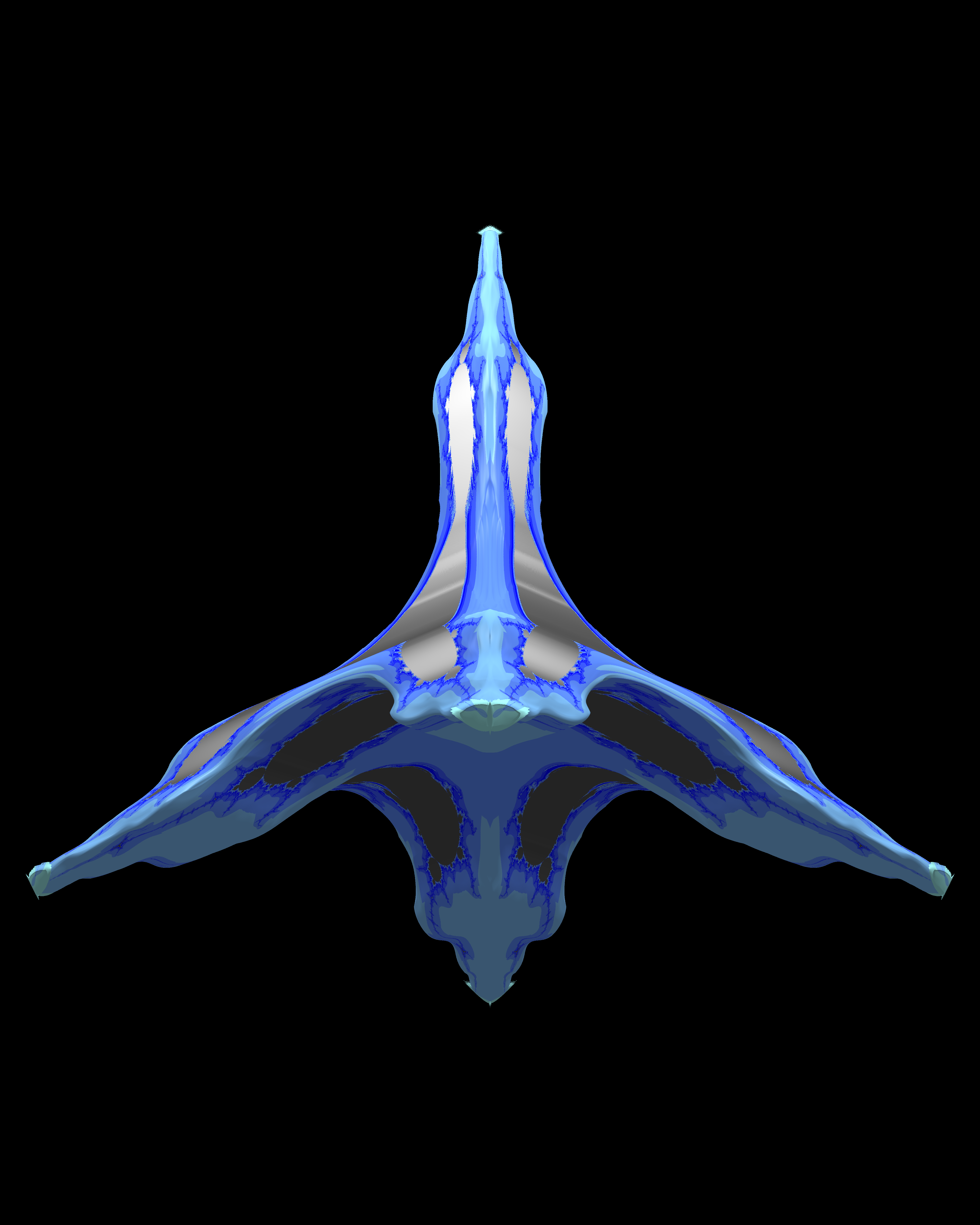}
    \caption{Global view of the Anti-Tetrabrot $\mathcal{T}^\ast$.}
    \label{fig:antiT-global}
\end{figure}

\begin{figure}[htbp]
\begin{subfigure}[b]{0.49\textwidth}
\centering
\includegraphics[height=0.68\textwidth]{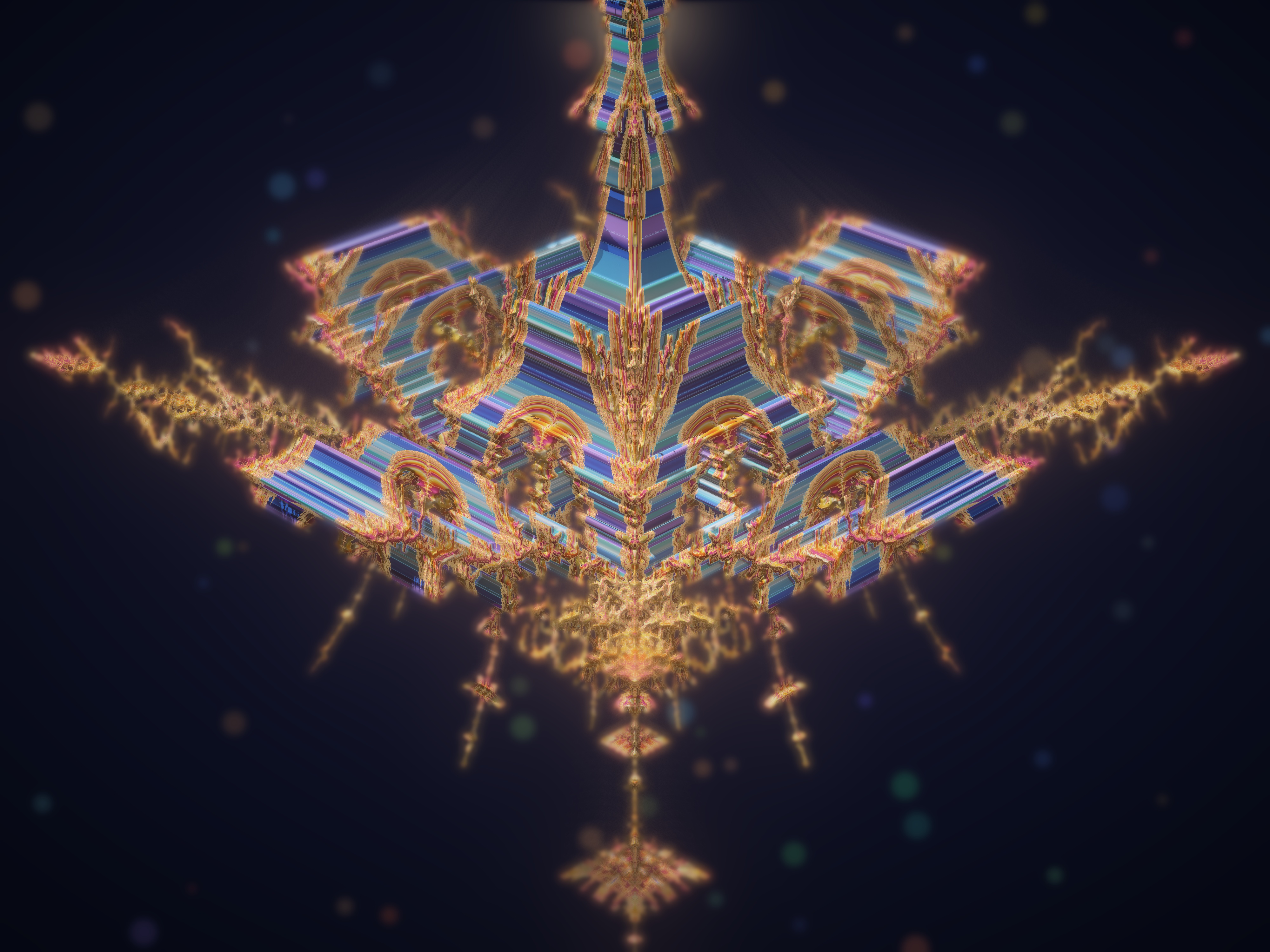}
\caption{Zoom showing an Anti-Tetrabrot.}
\label{fig:antiT-zoom}
\end{subfigure}
\begin{subfigure}[b]{0.49\textwidth}
\centering
\includegraphics[height=0.5\textwidth]{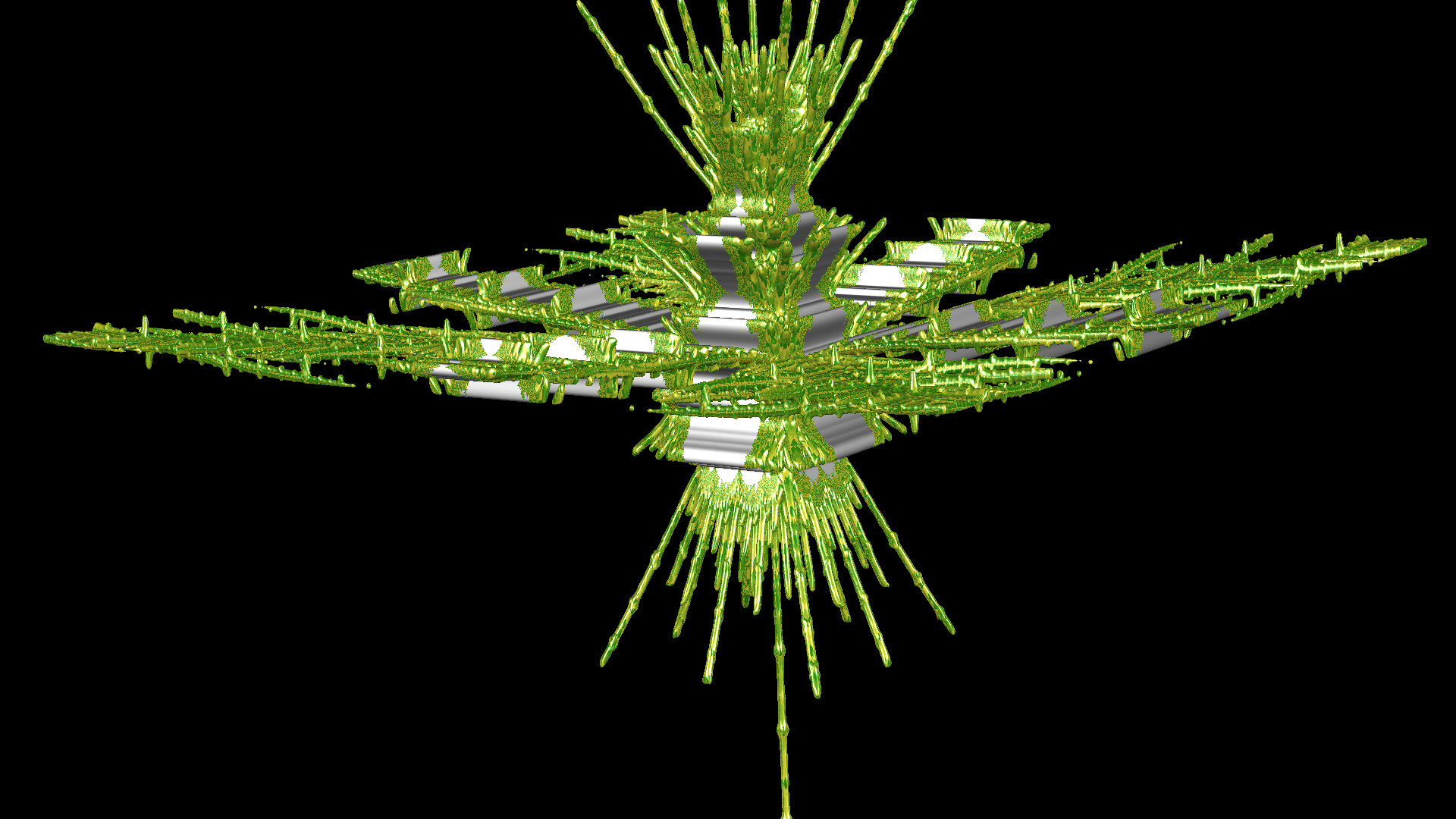}
\caption{Zoom showing a Tetrabrot.}
\label{fig:antiT-zoomTetrabrot}
\end{subfigure}
\caption{Zoom inside $\mathcal{T}^\ast$ rendered with the ray-marching algorithm.}
    \label{fig:antiT-Zoom}
\end{figure}

\begin{figure}
    \centering
    \includegraphics[height=0.5\textwidth]{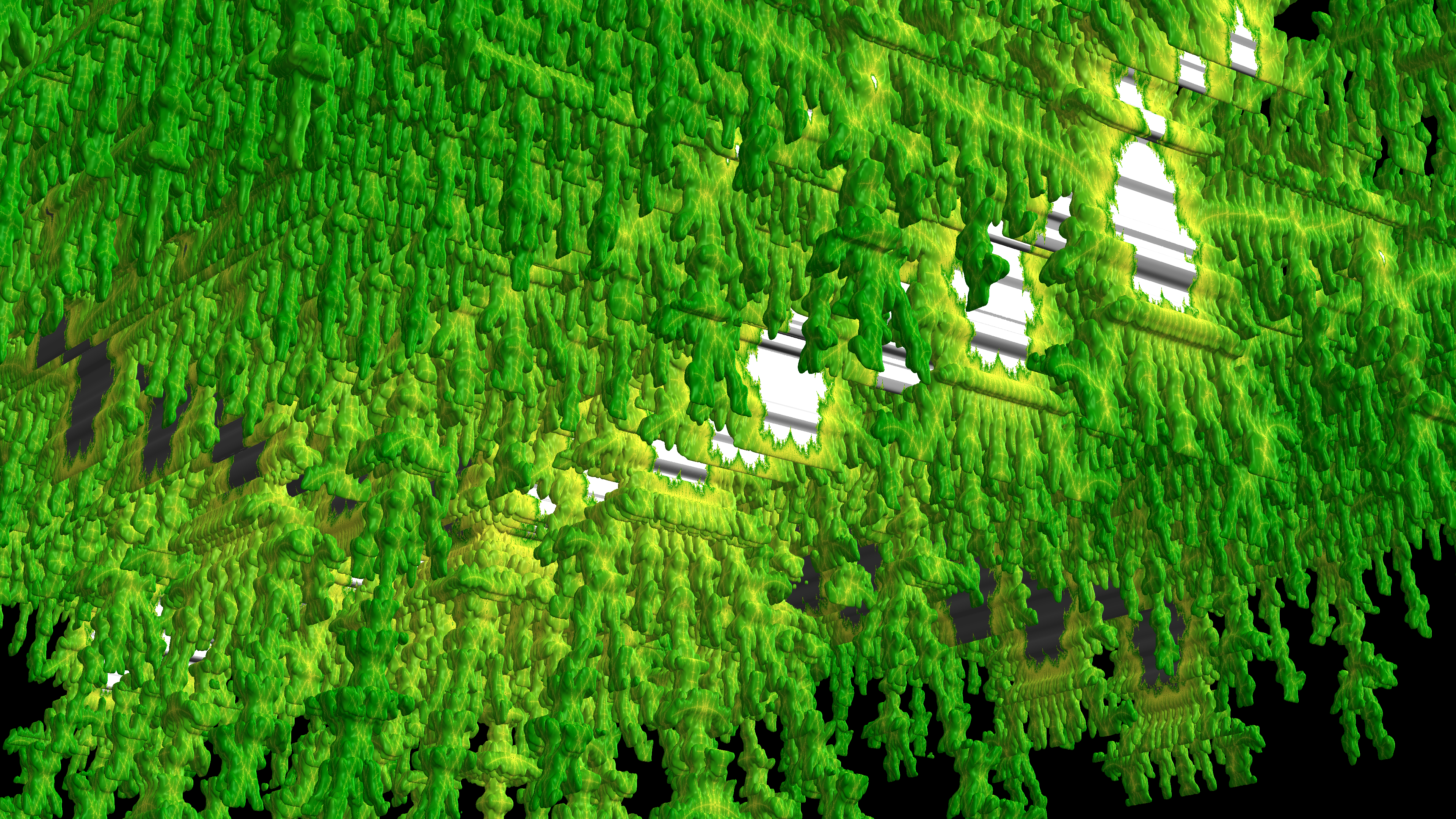}
    \caption{Tattoos of the Mandelbrot set inside $\mathcal{T}^\ast$ rendered with the ray-marching algorithm.}
    \label{fig:antiT-tatoos}
\end{figure}

\cref{alg:raymarch} gives an implementation of the ray-marching technique based on the lower bound stated in \cref{thm:step}. \cref{fig:antiT-global} displays the Anti-Tetrabrot rendered with \cref{alg:raymarch}. \cref{fig:antiT-zoom} shows a magnification of a portion of its boundary along the real axis. In this rendering, this region appears to contain a smaller and more intricate copy of the Anti-Tetrabrot. Whether this copy is homeomorphic to the whole Anti-Tetrabrot remains to be determined. Similarly, \cref{fig:antiT-zoomTetrabrot} magnifies another portion of the boundary, in which a smaller, more intricate copy of the Tetrabrot seems to emerge. Finally, \cref{fig:antiT-tatoos} shows a region of the Anti-Tetrabrot that contains ``tattoos'' of the Mandelbrot set.

\begin{algorithm}[htbp]
\caption{Ray marching of the Anti-Tetrabrot $\Tstar$}\label{alg:raymarch}
\begin{algorithmic}[1]
\Require degree $p\ge2$; ray origin $o\in\R^3$ and unit direction $v$; tolerance $\tau>0$; maximum number of iterations $n_{\max}$; maximum number of steps $s_{\max}$; bounding radius $\Rp=2^{1/(p-1)}$
\Ensure the parameter $t$ of the first point $o+tv$ found within distance $\tau$ of $\Tstar$, or ``miss''
\State $t\gets$ entry parameter of the ray into the ball $\conj{\B^3}(0,\Rp)$ (return ``miss'' if the ray does not meet it)
\For{$s=1$ to $s_{\max}$}
  \State $(x_1,x_2,x_3)\gets o+tv$;\quad $c_1\gets x_1+(x_2-x_3)\iu$;\quad $c_2\gets x_1+(x_2+x_3)\iu$ \Comment{\eqref{eq:slice-idem}}
  \For{$i=1,2$}
     \State $z\gets0$;\ $\Lambda\gets0$;\ $S\gets0$;\ $a_0\gets0$;\ $N_i\gets\infty$
     \For{$n=1$ to $n_{\max}$}
        \State $\Lambda\gets p\,\abs{z}^{p-1}\Lambda+1$;\quad $z\gets\conj{z}^{\,p}+c_i$;\quad $a_n\gets\abs{z}$ \Comment{$a_n=\abs{f_{c_i}^{\circ n}(0)}$ and $\Lambda=\Lambda_n$}
        \If{$a_n>\Rp$} $N_i\gets n$; \textbf{break}
        \Else\ $S\gets S+\Lambda/a_n$ \Comment{$S=S_{n+1}$}
        \EndIf
     \EndFor
     \If{$N_i=\infty$} $\rho_i\gets0$ \Comment{$c_i$ is treated as a point of $\Mstar$}
     \Else\ $\rho_i\gets\rho_{N_i}(c_i)$ by bisection on $\varepsilon_{N_i}(\rho)=a_{N_i}-\Rp$ using \eqref{eq:majorant}, or $\rho_i\gets\min\{(a_{N_i}-\Rp)/(e\Lambda),\,1/(e(p-1)S)\}$ \Comment{\cref{thm:DE-mandelbar,cor:DE-explicit}}
     \EndIf
  \EndFor
  \If{$\rho_1=\rho_2=0$} \Return $t$ \Comment{$c\in\Tstar$ up to $n_{\max}$}
  \EndIf
  \State $\delta\gets\sqrt{(\rho_1^2+\rho_2^2)/2}$ \Comment{\cref{thm:step}}
  \If{$\delta<\tau$} \Return $t$ \EndIf
  \State $t\gets t+\delta$
  \If{$\norm{o+tv}>\Rp$ and the ray is leaving the ball} \Return ``miss'' \EndIf
\EndFor
\State \Return ``miss''
\end{algorithmic}
\end{algorithm}

\section{Conclusion}\label{sec:conclusion}

We have shown that, for the conjugation $\dg$ of the bicomplex numbers, the anti-holomorphic dynamics of $Q_c(\eta)=(\eta^{\dg})^p+c$ is completely governed by the complex Mandelbar dynamics of $f_c(z)=\conj{z}^{\,p}+c$, through the idempotent representation. This gives, for every degree $p\ge2$, the Cartesian product structure of $\Mstartwo$ and $\Kstartwo{c}$; a Fatou--Julia theorem with the same three cases as in the holomorphic case \cite{Roc03,GPR09}; the escape radius $\Rp=2^{1/(p-1)}$, and the resulting divergence-layer algorithm; and rigorous certified escape discs for the Mandelbar sets themselves. Their combination yields a rigorous ray-marching algorithm for the Anti-Tetrabrot $\Tstar=\Mstartwo\cap\spanR\{1,\iu,\id\}$, the anti-holomorphic counterpart of the Tetrabrot. The Anti-Tetrabrot contains the Mandelbar set $\Mstar$ as two perpendicular slices and shares the reflection symmetries of the Tetrabrot.

Several questions remain open. (i) Is the Anti-Tetrabrot connected? The corresponding question for the Tetrabrot is the conjecture of \cite{Roc00}, and the non-path-connectedness of $\Mstar$ \cite{HS14} suggests that $\Tstar$ could have an even more intricate topology. (ii) Is there a Koebe-type two-sided estimate for $\dist(c,\Mstar)$, i.e.\ an estimate of the form $\dist(c,\Mstar)\asymp G_c(0)/\abs{\nabla_c G_c(0)}$? The map $\Phi(c)=\phi_c(c)$ being only real-analytic, a positive answer would require a genuinely new argument, and a negative answer would confirm that the certified discs of \cref{thm:DE-mandelbar} are the right tool.

\section*{Acknowledgements}
P.-O.~Paris\'e acknowledges financial support from the Natural Sciences and Engineering Research Council of Canada (NSERC) through grants \mbox{RGPIN-2026-04740} and \mbox{DGECR-2026-00390}.

\section*{Statement about the use of AI tools}
The results of \cref{subsec:DE-mandelbar}, and the ray-marching algorithm of \cref{sec:slices} built on them, were developed by Claude, a large language model created by Anthropic, in response to a prompt from the first author asking for a method to carry out the ray-marching algorithm for the Anti-Tetrabrot, since the distance estimation formula for the Mandelbrot set could not be generalized to the Mandelbar set. The models used were Claude Fable 5.1 and Claude Opus 5.5. The proofs of \cref{thm:DE-mandelbar} and \cref{cor:DE-explicit}, also produced by Claude, are gathered in Appendix \ref{app:proofs}, so that they are clearly separated from the rest of the paper. The authors reviewed, streamlined and rewrote the statements and proofs. The authors take full responsibility for their validity.

\FloatBarrier
\appendix
\section{Proofs of the results of Section~\ref{subsec:DE-mandelbar}}\label{app:proofs}

We give here the proofs of \cref{thm:DE-mandelbar,cor:DE-explicit}, with the notation of \cref{subsec:DE-mandelbar}. As explained in the Statement about the use of AI tools, these proofs were originally produced by Claude.

\begin{proof}[Proof of \cref{thm:DE-mandelbar}]
Let $c\in\conj{\B}(c_0,\rho)$ and $w_n:=f_c^{\circ n}(0)$. We show by induction that $\abs{w_n-z_n}\le\varepsilon_n(\rho)$ for $0\le n\le N$. This is clear for $n=0$. For the induction step we use the identity $u^p-v^p=(u-v)\sum_{j=0}^{p-1}u^{j}v^{p-1-j}$, which gives
\begin{equation}\label{eq:powerdiff}
\abs{u^p-v^p}\le p\max\{\abs{u},\abs{v}\}^{p-1}\abs{u-v}\qquad(u,v\in\C).
\end{equation}
Hence, since $\abs{w_n}\le\abs{z_n}+\varepsilon_n(\rho)$,
\[
\abs{w_{n+1}-z_{n+1}}=\abs{\conj{w_n}^{\,p}-\conj{z_n}^{\,p}+(c-c_0)}\le p\big(\abs{z_n}+\varepsilon_n(\rho)\big)^{p-1}\varepsilon_n(\rho)+\rho=\varepsilon_{n+1}(\rho).
\]
Therefore, $\abs{w_N}\ge\abs{z_N}-\varepsilon_N(\rho)>\Rp$ by \eqref{eq:cert-cond}, and $c\notin\Mstar$ by \cref{lem:escape}(3). This proves the first assertion, and \eqref{eq:rhoN} follows: every $\rho$ satisfying \eqref{eq:cert-cond} is a lower bound for $\dist(c_0,\Mstar)$. Since $\rho\mapsto\varepsilon_N(\rho)$ is continuous, strictly increasing, vanishes at $0$ and tends to $+\infty$, the set in \eqref{eq:rhoN} is an interval $[0,\rho_N)$ with $\rho_N>0$ the unique root of $\varepsilon_N(\rho)=\abs{z_N}-\Rp$.
\end{proof}

\begin{proof}[Proof of \cref{cor:DE-explicit}]
If $z_n=0$ for some $n\ge1$, then $z_{n+1}=c_0=z_1$ and the orbit of $0$ is periodic, hence bounded, contradicting $c_0\notin\Mstar$. Unrolling \eqref{eq:majorant} and the recursion of $\Lambda_n$ gives, for $1\le n\le N$,
\[
\varepsilon_n(\rho)=\rho\sum_{j=0}^{n-1}\ \prod_{i=j+1}^{n-1}p\big(\abs{z_i}+\varepsilon_i(\rho)\big)^{p-1},\qquad
\Lambda_n=\sum_{j=0}^{n-1}\ \prod_{i=j+1}^{n-1}p\abs{z_i}^{p-1},
\]
with the convention that empty products equal $1$. Comparing term by term, we get $\varepsilon_n(\rho)\ge\rho\Lambda_n$, which gives the last assertion, and
\[
\varepsilon_n(\rho)\le\rho\,\Lambda_n\prod_{i=1}^{n-1}\Big(1+\frac{\varepsilon_i(\rho)}{\abs{z_i}}\Big)^{p-1}\le\rho\,\Lambda_n\exp\Big((p-1)\sum_{i=1}^{n-1}\frac{\varepsilon_i(\rho)}{\abs{z_i}}\Big).
\]
Now assume $\rho\le1/(e(p-1)S_N)$. We claim that $\varepsilon_n(\rho)\le e\rho\Lambda_n$ for $0\le n\le N$. This holds for $n=0$; if it holds for all indices $<n$, then $(p-1)\sum_{i=1}^{n-1}\varepsilon_i(\rho)/\abs{z_i}\le(p-1)e\rho S_N\le1$, so the displayed inequality gives $\varepsilon_n(\rho)\le e\rho\Lambda_n$. Consequently, if in addition $\rho<(\abs{z_N}-\Rp)/(e\Lambda_N)$, then $\varepsilon_N(\rho)\le e\rho\Lambda_N<\abs{z_N}-\Rp$, and \eqref{eq:cert-cond} holds. Taking the supremum over such $\rho$ gives \eqref{eq:explicit}.
\end{proof}

\bibliographystyle{amsplain}
\bibliography{AT-biblio}

\end{document}